%% file: main.tex
\documentclass{manuscript}

\begin{document}
\title{A stationary density gradient equation on locally finite graphs}
\author{%
    Wenyuan Ma\thanks{E-mail: \href{mailto:wenyuanma1203@ruc.edu.cn}{\nolinkurl{wenyuanma1203@ruc.edu.cn}}}\\
    \affiliation{School of Mathematics, Renmin University of China, Beijing 100872, China}
}
\maketitle

\input{sections/abstract}

\input{sections/introduction}

\input{sections/variational-problem}

\input{sections/diffusion-limits}

\input{sections/potential-well}


\bibliographystyle{abbrv}
\bibliography{refs}
\end{document}

%% file: sections/abstract.tex
{\noindent\small{\bf Abstract }
    We study the stationary density gradient equation $-d\Delta u + u\log u = h(x)u$ on a connected, locally finite weighted graph.
    If $\mathrm{e}^h \in L^2(V)$, then for every $d > 0$ the energy has a unique global minimizer, which is a positive solution.
    The equation also has a unique positive solution in $H_0^1(V)$.
    As $d \to 0^+$, the minimizer converges to $\mathrm{e}^h$ in $L^2(V)$.
    As $d \to \infty$, it converges in $H^1(V)$ to $\mathrm{e}^{\bar h}$ if $h$ is integrable and to zero otherwise, where $\bar h$ denotes the mean of $h$.
    For $h = -\lambda a$ with $a \ge 0$ and a nonempty finite well $\Omega \coloneqq \{a = 0\} \subsetneq V$, the minimizers $u_\lambda$ decrease pointwise and converge in $H^1(V)$ to the positive Dirichlet solution on $\Omega$ as $\lambda \to \infty$.
    At each fixed $x \notin \Omega$, $u_\lambda(x) \sim C_d(x)\lambda^{-\operatorname{dist}(x,\Omega)}$ with $C_d(x) > 0$.
}

\vspace{1ex}
{\noindent\small{\bf Keywords}
    Density gradient equation, logarithmic nonlinearity, diffusion limits, potential well.}

\vspace{1ex}
{\noindent\small{\bf MSC 2020}
    35R02, 35J20, 35B40.}

%% file: sections/introduction.tex
\section{Introduction}
\label{sec:introduction}

Pinnau and Ruiz~\cite{PinnauRuiz2009} prove convergence of finite element schemes for the density gradient equation
\begin{equation*}
    -\varepsilon^2\frac{(\sqrt{n})''}{\sqrt{n}} + \log n + W(x) = 0, \qquad x \in (0, 1),
\end{equation*}
with positive Dirichlet data, where $n$ is the electron density, $W \in H^1(0, 1)$ the prescribed potential, and $\varepsilon > 0$ the scaled Planck constant. For multidimensional stationary quantum drift-diffusion, Chainais-Hillairet, Gisclon and J{\"u}ngel~\cite{ChainaisHillairetGisclonJungel2011} prove subsequential convergence of finite-volume solutions to a weak solution under Dirichlet conditions on the whole boundary.

With $u \coloneqq \sqrt{n}$, $d \coloneqq \varepsilon^2/2$ and $W = -2h$ in the scalar equation, we seek positive solutions of its analogue
\begin{equation}
    \label{eq:stationary}
    -d\Delta u + u\log u = h(x)u, \qquad x \in V,
\end{equation}
on a connected, locally finite weighted graph $G = (V, E)$ with prescribed $h\colon V \to \mathbb{R}$. In addition, the reaction term $h(x)u - u\log u = u\log(\mathrm{e}^{h(x)}/u)$ has the form of the Gompertz growth law.

Grigor'yan, Lin and Yang~\cite{GrigoryanLinYang2016Kazdan} study solvability of the Kazdan--Warner equation on finite connected graphs by variational methods and sub- and supersolutions. They obtain positive solutions of Yamabe type equations on bounded domains of locally finite graphs and on finite graphs by the mountain pass theorem~\cite{GrigoryanLinYang2016Yamabe}. They also give conditions for semilinear equations on locally finite graphs to admit positive solutions~\cite{GrigoryanLinYang2017}.

The quotient $(h(x)u - u\log u)/u = h(x) - \log u$ decreases strictly for $u > 0$. For homogeneous Dirichlet problems on smooth bounded domains, Brezis and Oswald~\cite{BrezisOswald1986} use this monotonicity to prove uniqueness of nonzero nonnegative solutions and characterize existence by first eigenvalues. On a finite measure space $(X, m)$, Casado-S{\'a}nchez, Molina-Becerra and Su{\'a}rez~\cite{CasadoSanchezMolinaBecerraSuarez2026} study
\begin{equation*}
    a_0(x)u(x) - \int_X \kappa(x, y)\bigl(u(y) - u(x)\bigr) \, \mathrm{d}m(y) = r(x)u(x)\log\frac{K(x)}{u(x)},
\end{equation*}
where $0 \le a_0 \in L^\infty(X)$ and $r, K \in L^\infty(X)$ have positive essential infima. Under their assumptions on the bounded symmetric kernel, each component has a unique positive equilibrium. This includes \eqref{eq:stationary} on finite connected weighted graphs with at least two vertices. On general locally finite graphs, we allow the total vertex measure to be infinite and work under the assumption $\mathrm{e}^h \in L^2(V)$ introduced below.

In Elbetch's Gompertz example~\cite{Elbetch2023} on a finite connected network, fast symmetric migration with equal growth rates gives the geometric mean of the carrying capacities as the equilibrium limit in every patch. For linear diffusion with homogeneous Neumann conditions on a bounded smooth domain, the integral condition of Elbetch and Alliti~\cite{ElbetchAlliti2025} gives the geometric mean weighted by the growth rate. Bulai, Gladiali and Pellacci~\cite{BulaiGladialiPellacci2026} study optimal tumor treatment on a bounded connected $C^2$ domain $D$ using
\begin{equation*}
    -d\Delta u = s(x)u\log\frac{K}{u} - m(x)u \quad \text{in } D, \qquad \partial_\nu u = 0 \quad \text{on } \partial D,
\end{equation*}
where $s$ is the growth rate and $K > 0$ the carrying capacity. For each fixed admissible control $m$, the positive equilibrium tends to $K\mathrm{e}^{-m/s}$ in $L^q(D)$, $1 \le q < \infty$, as $d \to 0^+$, and to $K\exp(-\bar{m}/\bar{s})$ in $H^1(D)$ as $d \to \infty$, where bars denote spatial averages.

On locally finite graphs, Chang, Wang and Yan~\cite{ChangWangYan2023} obtain ground states of the logarithmic Schr{\"o}dinger equation
\begin{equation*}
    -\Delta u + a(x)u = u\log u^2, \qquad x \in V,
\end{equation*}
by the Nehari manifold method or the mountain pass theorem, under conditions allowing $a$ to change sign. For a Schr{\"o}dinger equation with a power nonlinearity, Zhang and Zhao~\cite{ZhangZhao2018} prove that, as a potential well deepens, a subsequence of ground states converges in the $H^1(V)$ norm to a Dirichlet ground state on the well. Chang, R{\u{a}}dulescu, Wang and Yan~\cite{ChangRadulescuWangYan2023} obtain least energy sign-changing solutions of the logarithmic equation for sufficiently deep wells. If the well contains at least two vertices, a subsequence converges in the same norm to a least energy sign-changing solution of the Dirichlet problem on the well.

In \eqref{eq:stationary}, the logarithmic term has the opposite sign, so the associated energy is bounded below and we construct a positive solution by direct minimization. We then study both diffusion limits and determine how the minimizer decays outside a deep potential well.

To state our main results, we first introduce some notation. Let $G = (V, E)$ be a connected, locally finite weighted graph without self-loops or multiple edges. At each vertex $x \in V$, the graph Laplacian is
\begin{equation*}
    \Delta u(x) \coloneqq \frac{1}{\mu(x)} \sum_{y \sim x} \omega_{xy}\bigl(u(y) - u(x)\bigr),
\end{equation*}
where $\mu(x) > 0$ is the vertex measure, $y \sim x$ denotes adjacency, and $\omega_{xy} = \omega_{yx} > 0$ is the weight of the edge $xy \in E$. For $A \subset V$, we write $\mu(A) \coloneqq \sum\limits_{x \in A} \mu(x)$.

For $u\colon V \to \mathbb{R}$, we define its gradient at $x \in V$ by
\begin{equation*}
    \nabla u(x) \coloneqq \left(\sqrt{\frac{\omega_{xy_i}}{2\mu(x)}}\bigl(u(y_i) - u(x)\bigr)\right)_{i = 1}^{\ell_x},
\end{equation*}
where $y_1, \dotsc, y_{\ell_x}$ are the neighbors of $x$. Its Euclidean length is
\begin{equation*}
    |\nabla u|(x) = \left(\frac{1}{2\mu(x)} \sum_{y \sim x} \omega_{xy}\bigl(u(y) - u(x)\bigr)^2\right)^{1/2}.
\end{equation*}
For $u, v\colon V \to \mathbb{R}$, the corresponding inner product at $x$ is
\begin{equation*}
    \nabla u(x) \cdot \nabla v(x) = \frac{1}{2\mu(x)} \sum_{y \sim x} \omega_{xy}\bigl(u(y) - u(x)\bigr)\bigl(v(y) - v(x)\bigr).
\end{equation*}

For $1 \le q < \infty$, define
\begin{equation*}
    \|u\|_{L^q(V)} \coloneqq \left(\int_V |u|^q \, \mathrm{d}\mu\right)^{1/q}, \qquad \|u\|_{L^\infty(V)} \coloneqq \sup_{x \in V} |u(x)|,
\end{equation*}
where, whenever the negative part of $f$ is summable with respect to $\mu$,
\begin{equation*}
    \int_V f \, \mathrm{d}\mu \coloneqq \sum_{x \in V} \mu(x)f(x).
\end{equation*}
For $1 \le q \le \infty$, let $L^q(V) \coloneqq \{u\colon V \to \mathbb{R} \colon \|u\|_{L^q(V)} < \infty\}$. We use the Sobolev space
\begin{equation*}
    H^1(V) \coloneqq \{u \in L^2(V) \colon |\nabla u| \in L^2(V)\}
\end{equation*}
with the norm
\begin{equation*}
    \|u\|_{H^1(V)} \coloneqq \left(\int_V \bigl(|u|^2 + |\nabla u|^2\bigr) \, \mathrm{d}\mu\right)^{1/2}.
\end{equation*}

We write $u_m \to u$ in $V$ if $u_m(x) \to u(x)$ for every $x \in V$. Throughout the paper, we assume that $h\colon V \to \mathbb{R}$ satisfies $\mathrm{e}^h \in L^2(V)$.

For each $x \in V$, define $g_x\colon [0, \infty) \to \mathbb{R}$ by
\begin{equation*}
    g_x(s) \coloneqq s^2\bigl(\log s^2 - 2h(x) - 1\bigr), \quad s > 0,
\end{equation*}
and $g_x(0) \coloneqq 0$. For nonnegative $u \in H^1(V)$, define
\begin{equation*}
    J_{d,h}(u) \coloneqq \frac{d}{2} \int_V |\nabla u|^2 \, \mathrm{d}\mu + \frac{1}{4} \int_V g_x(u(x)) \, \mathrm{d}\mu.
\end{equation*}
With $s\log s$ extended by zero at $s = 0$, we set
\begin{equation*}
    \mathcal{D}_h \coloneqq \{u \in H^1(V) \colon u \ge 0,\ u^2(\log u - h) \in L^1(V)\}.
\end{equation*}
Let $C_c(V)$ denote the space of finitely supported real-valued functions on $V$.
For $u \in \mathcal{D}_h$ positive on $V$ and any $\phi \in C_c(V)$, the derivative of $J_{d,h}(u + t\phi)$ at $t = 0$ is given by
\begin{equation*}
    \langle J'_{d,h}(u), \phi \rangle = d \int_V \nabla u \cdot \nabla \phi \, \mathrm{d}\mu + \int_V u\phi\log u \, \mathrm{d}\mu - \int_V h(x)u\phi \, \mathrm{d}\mu.
\end{equation*}

\begin{theorem}
    \label{thm:minimizer}
    Assume that $\mathrm{e}^h \in L^2(V)$. For every $d > 0$, the functional $J_{d,h}$ has a unique global minimizer $u_{d,h}$ on $\mathcal{D}_h$. This minimizer is positive at every vertex and solves \eqref{eq:stationary}.
\end{theorem}

We set
\begin{equation*}
    H_0^1(V) \coloneqq \overline{C_c(V)}^{H^1(V)}, \qquad \mathcal{D}_{h,0} \coloneqq \mathcal{D}_h \cap H_0^1(V).
\end{equation*}
Tian and Zhao~\cite{TianZhao2025} give an example of a locally finite tree with $H_0^1(V) \subsetneq H^1(V)$. We prove uniqueness of positive solutions of \eqref{eq:stationary} in $H_0^1(V)$.

\begin{proposition}
    \label{prop:h01-uniqueness}
    Assume that $\mathrm{e}^h \in L^2(V)$. For every $d > 0$, equation \eqref{eq:stationary} has a unique positive solution in $H_0^1(V)$. This solution is the unique global minimizer of $J_{d,h}$ on $\mathcal{D}_{h,0}$.
\end{proposition}

\begin{remark}
    In general, positive solutions of \eqref{eq:stationary} need not be unique in $H^1(V)$. Indeed, whenever $\mu(V) < \infty$ and $1 \notin H_0^1(V)$, as in the tree example of \cite{TianZhao2025}, taking $h \equiv 0$ gives $\mathrm{e}^h \equiv 1 \in L^2(V)$. Then the constant function $1 \in H^1(V) \setminus H_0^1(V)$ solves \eqref{eq:stationary}, whereas Proposition~\ref{prop:h01-uniqueness} yields a positive solution in $H_0^1(V)$. Hence \eqref{eq:stationary} admits at least two distinct positive solutions in $H^1(V)$ for every $d > 0$.
\end{remark}

With $h$ fixed, we first consider the limit as $d \to 0^+$ and then the limit as $d \to \infty$.

\begin{theorem}
    \label{thm:small-diffusion}
    Fix $h$ with $\mathrm{e}^h \in L^2(V)$. For each sufficiently small $d > 0$, let $v_d \in \mathcal{D}_h$ be a positive solution of \eqref{eq:stationary}.
    \begin{enumerate}[(i)]
        \item If $\limsup\limits_{d \to 0^+} \int_V g_x(v_d(x)) \, \mathrm{d}\mu < +\infty$, then $v_d \to \mathrm{e}^h$ in $L^2(V)$.
        \item $v_d \to \mathrm{e}^h$ in $L^2(V)$ if and only if
        \begin{equation*}
            \limsup_{d \to 0^+} \|v_d\|_{L^2(V)} \le \|\mathrm{e}^h\|_{L^2(V)}.
        \end{equation*}
    \end{enumerate}
\end{theorem}

\begin{remark}
    For the minimizer $u_{d,h}$ in Theorem~\ref{thm:minimizer}, since
    \begin{equation*}
        \int_V g_x(u_{d,h}(x)) \, \mathrm{d}\mu \le 4J_{d,h}(u_{d,h}) \le 4J_{d,h}(0) = 0,
    \end{equation*}
    Theorem~\ref{thm:small-diffusion}(i) gives $u_{d,h} \to \mathrm{e}^h$ in $L^2(V)$ as $d \to 0^+$.
\end{remark}

The next theorem describes the limit as $d \to \infty$.

\begin{theorem}
    \label{thm:large-diffusion}
    Fix $h$ with $\mathrm{e}^h \in L^2(V)$. For each sufficiently large $d > 0$, let $w_d \in \mathcal{D}_h$.
    \begin{enumerate}[(i)]
        \item If $h \notin L^1(V)$ and
        \begin{equation}
            \label{eq:large-diffusion-energy-upper-bound}
            \limsup_{d \to \infty} J_{d,h}(w_d) < +\infty,
        \end{equation}
        then $w_d \to 0$ in $H^1(V)$ as $d \to \infty$.
        \item Assume $h \in L^1(V)$ and set
        \begin{equation*}
            \bar{h} \coloneqq \frac{1}{\mu(V)} \int_V h \, \mathrm{d}\mu.
        \end{equation*}
        If
        \begin{equation}
            \label{eq:large-diffusion-mean-energy}
            \limsup_{d \to \infty} J_{d,h}(w_d) \le -\frac{\mu(V)}{4}\mathrm{e}^{2\bar{h}},
        \end{equation}
        then, as $d \to \infty$,
        \begin{equation*}
            w_d \to \mathrm{e}^{\bar{h}} \quad \text{in } H^1(V), \qquad d \int_V |\nabla w_d|^2 \, \mathrm{d}\mu \to 0.
        \end{equation*}
    \end{enumerate}
\end{theorem}

\begin{remark}
    Theorem~\ref{thm:large-diffusion} applies to the minimizers $u_{d,h}$ by comparison with $0$ in (i) and with the constant $\mathrm{e}^{\bar{h}}$ in (ii).
\end{remark}

We now fix $d > 0$ and consider a potential well by taking $h = -\lambda a$ in \eqref{eq:stationary}. Let $a\colon V \to [0, \infty)$ have a nonempty, finite zero set $\Omega \coloneqq \{x \in V \colon a(x) = 0\}$ with $\Omega \ne V$. Assume that $\mathrm{e}^{-\lambda_0 a} \in L^2(V)$ for some $\lambda_0 > 0$. For $\lambda \ge \lambda_0$, let $u_\lambda \coloneqq u_{d,-\lambda a}$ be the global minimizer given by Theorem~\ref{thm:minimizer}. It satisfies
\begin{equation}
    \label{eq:potential-well}
    -d\Delta u_\lambda + u_\lambda \log u_\lambda + \lambda a(x)u_\lambda = 0, \qquad x \in V.
\end{equation}
The convergence results in~\cite{ZhangZhao2018,ChangRadulescuWangYan2023} hold along subsequences. For \eqref{eq:potential-well}, the minimizers $u_\lambda$ decrease strictly at each vertex as $\lambda$ increases, and the entire family converges in $H^1(V)$.

\begin{theorem}
    \label{thm:potential-well}
    \begin{enumerate}[(i)]
        \item For every $\lambda_0 \le \lambda_1 < \lambda_2$,
        \begin{equation*}
            u_{\lambda_2}(x) < u_{\lambda_1}(x), \qquad x \in V.
        \end{equation*}
        \item There is a unique function $U_d\colon V \to [0, \infty)$ satisfying
        \begin{equation}
            \label{eq:well-dirichlet}
            \begin{cases}
                -d\Delta U_d + U_d\log U_d = 0, & x \in \Omega,\\
                U_d > 0, & x \in \Omega,\\
                U_d = 0, & x \in V \setminus \Omega.
            \end{cases}
        \end{equation}
        As $\lambda \to \infty$,
        \begin{equation*}
            u_\lambda \to U_d \quad \text{in } H^1(V).
        \end{equation*}
    \end{enumerate}
\end{theorem}

\begin{remark}
    By Theorem~\ref{thm:potential-well}(ii), the electron density concentrates in $\Omega$ in the sense that
    \begin{equation*}
        \lim_{\lambda \to \infty} \int_{V \setminus \Omega} u_\lambda^2 \, \mathrm{d}\mu = 0.
    \end{equation*}
\end{remark}

On finite graphs, Lin, Lippner and Yau~\cite{LinLippnerYau2012} express low-lying Schr{\"o}dinger eigenfunctions outside the wells as sums over walks that first enter a well. We now determine the decay rate of $u_\lambda(x)$ at each fixed $x \notin \Omega$ in terms of its distance to $\Omega$. For $x, y \in V$, the graph distance $\operatorname{dist}(x, y)$ is the least number of edges in a path from $x$ to $y$. For $x \in V$, set
\begin{equation*}
    k(x) \coloneqq \operatorname{dist}(x, \Omega) = \min_{y \in \Omega} \operatorname{dist}(x, y).
\end{equation*}

\begin{theorem}
    \label{thm:exterior-decay}
    Define $C_d(x)$ recursively in order of increasing $k(x)$ by
    \begin{equation}
        \label{eq:exterior-coefficient}
        C_d(x) \coloneqq \begin{dcases}
            U_d(x), & x \in \Omega,\\
            \frac{d}{\mu(x)a(x)} \sum_{\substack{y \sim x \\ k(y) = k(x) - 1}} \omega_{xy} C_d(y), & x \in V \setminus \Omega.
        \end{dcases}
    \end{equation}
    Then for each fixed $x \in V \setminus \Omega$,
    \begin{equation*}
        \lim_{\lambda \to \infty} \lambda^{k(x)} u_\lambda(x) = C_d(x) \in (0, \infty).
    \end{equation*}
\end{theorem}

The paper is organized as follows. In Section~\ref{sec:variational-problem}, we construct a positive solution by energy minimization and prove uniqueness in $H_0^1(V)$. Section~\ref{sec:diffusion-limits} treats the small and large diffusion limits. In Section~\ref{sec:potential-well}, we study the limit of the minimizers as the potential well deepens and determine their decay rate outside the well.

%% file: sections/variational-problem.tex
\section{Existence of a positive solution}
\label{sec:variational-problem}

Taking $p = 2$ and $m \in \{0, 1\}$ in the result of Shao, Yang and Zhao~\cite[Theorem~1.1(ii)]{ShaoYangZhao2025} gives the following lemma.

\begin{lemma}
    \label{lem:h1-reflexive}
    The spaces $H^1(V)$ and $L^2(V)$ are reflexive.
\end{lemma}

To prove Theorem~\ref{thm:minimizer}, we minimize $J_{d,h}$ on $\mathcal{D}_h$. Once a minimizer is found, varying its value at a single vertex shows that it is positive throughout $V$.

\begin{proof}[Proof of Theorem~\ref{thm:minimizer}]
Fix $d > 0$. For $a, b > 0$, we use the inequality~\cite{DesvillettesFellnerTang2017}
\begin{equation}
    \label{eq:log-lower-bound}
    a\log(a/b) - a + b \ge (\sqrt{a} - \sqrt{b})^2,
\end{equation}
which extends to $a = 0$ by continuity. Taking $a = s^2$ and $b = \mathrm{e}^{2h(x)}$ gives
\begin{equation}
    \label{eq:gx-lower-bound}
    g_x(s) + \mathrm{e}^{2h(x)} \ge (s - \mathrm{e}^{h(x)})^2, \qquad s \ge 0.
\end{equation}
Since $\mathrm{e}^h \in L^2(V)$ and $J_{d,h}(0) = 0$, it follows that
\begin{equation*}
    -\frac{1}{4}\|\mathrm{e}^h\|_{L^2(V)}^2 \le \inf_{v \in \mathcal{D}_h} J_{d,h}(v) \le 0.
\end{equation*}
Choose $\{u_m\} \subset \mathcal{D}_h$ such that
\begin{equation*}
    J_{d,h}(u_m) \to \inf_{v \in \mathcal{D}_h} J_{d,h}(v) \qquad \text{as } m \to \infty.
\end{equation*}

By \eqref{eq:gx-lower-bound}, there exists $C > 0$ such that for every $m$,
\begin{equation*}
    \frac{d}{2}\int_V |\nabla u_m|^2 \, \mathrm{d}\mu + \frac{1}{4}\|u_m - \mathrm{e}^h\|_{L^2(V)}^2 \le J_{d,h}(u_m) + \frac{1}{4}\|\mathrm{e}^h\|_{L^2(V)}^2 \le C.
\end{equation*}
Consequently,
\begin{equation*}
    \int_V |\nabla u_m|^2 \, \mathrm{d}\mu \le \frac{2C}{d}
\end{equation*}
and
\begin{equation*}
    \|u_m\|_{L^2(V)} \le \|u_m - \mathrm{e}^h\|_{L^2(V)} + \|\mathrm{e}^h\|_{L^2(V)} \le 2\sqrt{C} + \|\mathrm{e}^h\|_{L^2(V)}.
\end{equation*}
Thus $\{u_m\}$ is bounded in $H^1(V)$. By Lemma~\ref{lem:h1-reflexive}, there exists $u \in H^1(V)$ such that, after passing to a subsequence,
\begin{equation*}
    u_m \rightharpoonup u \qquad \text{in } H^1(V).
\end{equation*}

Since $u_m \rightharpoonup u$ in $L^2(V)$, we have for each $x \in V$
\begin{equation*}
    \mu(x)\bigl(u_m(x) - u(x)\bigr) = \int_V (u_m - u)\mathbf{1}_{\{x\}} \, \mathrm{d}\mu \to 0.
\end{equation*}
Hence $u_m \to u$ in $V$ and $u \ge 0$. Since each vertex has finitely many neighbors,
\begin{equation*}
    |\nabla u_m| \to |\nabla u| \quad \text{in } V.
\end{equation*}

By \eqref{eq:gx-lower-bound} and Fatou's lemma,
\begin{equation*}
    J_{d,h}(u) \le \liminf_{m \to \infty} J_{d,h}(u_m) = \inf_{v \in \mathcal{D}_h} J_{d,h}(v).
\end{equation*}
In particular, $g_x(u(x))$ is integrable by \eqref{eq:gx-lower-bound}. Since $2u^2(\log u - h) = g_x(u) + u^2$, we have $u \in \mathcal{D}_h$, so $u$ attains the infimum.

We next show that $u > 0$ on $V$. Suppose, for contradiction, that $u(x_0) = 0$ for some $x_0 \in V$. Following Friedman's construction in the proof of \cite[Theorem~2.3]{Friedman1993}, we define
\begin{equation*}
    w(x) \coloneqq \begin{cases}
        u(x), & x \ne x_0,\\
        \delta, & x = x_0,
    \end{cases}
\end{equation*}
where $\delta$ satisfies
\begin{equation*}
    0 < \delta \le \mathrm{e}^{h(x_0) - \frac{d}{\mu(x_0)} \sum\limits_{y \sim x_0} \omega_{x_0y}}.
\end{equation*}
Since $x_0$ has finitely many neighbors, $w \in \mathcal{D}_h$. At $x_0$ we have
\begin{equation*}
    |\nabla w|^2(x_0) - |\nabla u|^2(x_0) = \frac{1}{2\mu(x_0)} \sum_{y \sim x_0} \omega_{x_0y}\bigl(\delta^2 - 2\delta u(y)\bigr),
\end{equation*}
and at each neighbor $y \sim x_0$,
\begin{equation*}
    |\nabla w|^2(y) - |\nabla u|^2(y) = \frac{\omega_{x_0y}}{2\mu(y)}\bigl(\delta^2 - 2\delta u(y)\bigr).
\end{equation*}
At every other vertex the gradients agree. Summing and using $u(y) \ge 0$ and the choice of $\delta$, we obtain
\begin{equation*}
    \begin{aligned}
        J_{d,h}(w) - J_{d,h}(u)
        & = \frac{d}{2}\delta^2 \sum_{y \sim x_0} \omega_{x_0y} - d\delta \sum_{y \sim x_0} \omega_{x_0y}u(y)\\
        & \quad + \frac{\mu(x_0)}{2}\delta^2\log\delta - \frac{\mu(x_0)}{4}\delta^2 - \frac{\mu(x_0)}{2}h(x_0)\delta^2\\
        & \le \delta^2 \left(\frac{d}{2}\sum_{y \sim x_0} \omega_{x_0y} + \frac{\mu(x_0)}{2}\bigl(\log\delta - h(x_0)\bigr) - \frac{\mu(x_0)}{4}\right)\\
        & < 0.
    \end{aligned}
\end{equation*}
This contradicts the minimality of $u$. Hence $u > 0$ on $V$.

By the minimality of $u$, for every $\phi \in C_c(V)$ we have
\begin{equation*}
    \langle J'_{d,h}(u), \phi \rangle = 0.
\end{equation*}
For each $x \in V$, take $\phi = \mathbf{1}_{\{x\}}$. It follows that $u$ is a positive solution of \eqref{eq:stationary}.

We prove uniqueness by the method of \cite{ChainaisHillairetGisclonJungel2011}. Suppose, for contradiction, that $u$ and $v$ are two distinct minimizers. Set
\begin{equation*}
    w \coloneqq \sqrt{\frac{u^2 + v^2}{2}}.
\end{equation*}
By the reverse triangle inequality in $\mathbb{R}^2$, for each $y \sim x$ we have
\begin{equation*}
    (w(y) - w(x))^2 \le \frac{1}{2}(u(y) - u(x))^2 + \frac{1}{2}(v(y) - v(x))^2.
\end{equation*}
Hence
\begin{equation*}
    \frac{d}{2}\int_V |\nabla w|^2 \, \mathrm{d}\mu \le \frac{d}{4}\int_V |\nabla u|^2 \, \mathrm{d}\mu + \frac{d}{4}\int_V |\nabla v|^2 \, \mathrm{d}\mu.
\end{equation*}
By the strict convexity of $s\log s$,
\begin{equation*}
    \frac{1}{4}w^2\log w^2 \le \frac{1}{8}u^2\log u^2 + \frac{1}{8}v^2\log v^2,
\end{equation*}
with strict inequality wherever $u \ne v$. Hence
\begin{equation*}
    g_x(w(x)) \le \frac{1}{2}g_x(u(x)) + \frac{1}{2}g_x(v(x)), \qquad x \in V.
\end{equation*}
Together with \eqref{eq:gx-lower-bound}, this gives $w \in \mathcal{D}_h$. Since $u$ and $v$ are distinct, we obtain
\begin{equation*}
    J_{d,h}(w) < \frac{1}{2}J_{d,h}(u) + \frac{1}{2}J_{d,h}(v) = \inf_{z \in \mathcal{D}_h} J_{d,h}(z).
\end{equation*}
This contradiction proves uniqueness.
\end{proof}

\begin{remark}
    Theorem~\ref{thm:minimizer} also holds if $G$ is disconnected, since $H^1(V)$ remains a Hilbert space and is therefore reflexive, and connectedness is not used elsewhere in the proof.
\end{remark}

We now turn to the uniqueness of positive solutions of \eqref{eq:stationary} in $H_0^1(V)$.

\begin{proof}[Proof of Proposition~\ref{prop:h01-uniqueness}]
Fix $d > 0$. The space $H_0^1(V)$ is weakly closed in $H^1(V)$ and contains $\mathbf{1}_{\{x\}}$ for every $x \in V$. Arguing as in the proof of Theorem~\ref{thm:minimizer}, we obtain a minimizer of $J_{d,h}$ on $\mathcal{D}_{h,0}$ that is positive on $V$ and solves \eqref{eq:stationary}.

Let $u \in H_0^1(V)$ be any positive solution of \eqref{eq:stationary}. Applying the results of Keller, Lenz and Wojciechowski~\cite[Corollary~6.4 and Lemma~6.6(b)]{KellerLenzWojciechowski2021} to a sequence in $C_c(V)$ converging to $u$ in $H^1(V)$, we obtain $u_m \in C_c(V)$ such that
\begin{equation*}
    0 \le u_m(x) \uparrow u(x) \quad \text{in } V, \qquad \int_V |\nabla(u_m - u)|^2 \, \mathrm{d}\mu \to 0.
\end{equation*}
Hence $u_m \to u$ in $L^2(V)$, and therefore in $H^1(V)$. Testing \eqref{eq:stationary} with $u_m$ gives
\begin{equation}
    \label{eq:h01-test-um}
    d\int_V \nabla u \cdot \nabla u_m \, \mathrm{d}\mu + \int_V uu_m(\log u - h) \, \mathrm{d}\mu = 0.
\end{equation}
Since $t^2(\log t)^- \le 1/(2\mathrm{e})$ for $t > 0$, taking $t = u\mathrm{e}^{-h}$ gives
\begin{equation*}
    0 \le uu_m(\log u - h)^- \le u^2(\log u - h)^- \le \frac{1}{2}\mathrm{e}^{2h - 1} \in L^1(V),
\end{equation*}
where $r^+ \coloneqq \max\{r, 0\}$ and $r^- \coloneqq \max\{-r, 0\}$. Applying monotone convergence to the positive and negative parts of $uu_m(\log u - h)$ in \eqref{eq:h01-test-um}, we obtain
\begin{equation*}
    \int_V u^2(\log u - h)^+ \, \mathrm{d}\mu = \int_V u^2(\log u - h)^- \, \mathrm{d}\mu - d\int_V |\nabla u|^2 \, \mathrm{d}\mu < \infty.
\end{equation*}
Thus $u \in \mathcal{D}_{h,0}$ and
\begin{equation}
    \label{eq:h01-energy-u}
    J_{d,h}(u) = -\frac{1}{4}\int_V u^2 \, \mathrm{d}\mu.
\end{equation}

For nonnegative $\phi \in C_c(V)$, testing \eqref{eq:stationary} with $\phi^2/u \in C_c(V)$ gives
\begin{equation*}
    d\int_V \nabla u \cdot \nabla\left(\frac{\phi^2}{u}\right) \, \mathrm{d}\mu = \int_V (h - \log u)\phi^2 \, \mathrm{d}\mu.
\end{equation*}
The discrete Picone inequality of Brasco and Franzina~\cite[Proposition~4.2]{BrascoFranzina2014} with $p = q = 2$ gives, for each $y \sim x$,
\begin{equation*}
    \bigl(u(y) - u(x)\bigr)\left(\frac{\phi(y)^2}{u(y)} - \frac{\phi(x)^2}{u(x)}\right) \le \bigl(\phi(y) - \phi(x)\bigr)^2.
\end{equation*}
Summing over the edges with weights $\omega_{xy}$ yields
\begin{equation}
    \label{eq:h01-picone-phi}
    d\int_V |\nabla \phi|^2 \, \mathrm{d}\mu \ge \int_V (h - \log u)\phi^2 \, \mathrm{d}\mu.
\end{equation}
By \eqref{eq:h01-energy-u}, \eqref{eq:h01-picone-phi} and \eqref{eq:log-lower-bound},
\begin{equation}
    \label{eq:h01-energy-diff-phi}
    4\bigl(J_{d,h}(\phi) - J_{d,h}(u)\bigr) \ge \int_V \left(\phi^2\log\frac{\phi^2}{u^2} - \phi^2 + u^2\right) \, \mathrm{d}\mu \ge \int_V (\phi - u)^2 \, \mathrm{d}\mu.
\end{equation}

For $v \in \mathcal{D}_{h,0}$, choose $v_m \in C_c(V)$ as above, so that
\begin{equation*}
    0 \le v_m(x) \uparrow v(x) \quad \text{in } V, \qquad v_m \to v \quad \text{in } H^1(V).
\end{equation*}
It follows that
\begin{equation*}
    -\mathrm{e}^{2h(x)} \le g_x(v_m(x)) \le g_x(v(x))^+, \qquad x \in V.
\end{equation*}
Both bounds are integrable since $\mathrm{e}^h \in L^2(V)$ and $v \in \mathcal{D}_h$. Hence
\begin{equation*}
    J_{d,h}(v_m) \to J_{d,h}(v).
\end{equation*}
Taking $\phi = v_m$ in \eqref{eq:h01-energy-diff-phi} and letting $m \to \infty$ gives
\begin{equation*}
    J_{d,h}(v) - J_{d,h}(u) \ge \frac{1}{4}\|v - u\|_{L^2(V)}^2.
\end{equation*}
Thus $u$ is the unique minimizer on $\mathcal{D}_{h,0}$ and the unique positive solution in $H_0^1(V)$.
\end{proof}

%% file: sections/diffusion-limits.tex
\section{Limits as the diffusion coefficient varies}
\label{sec:diffusion-limits}

In the proofs of Theorems~\ref{thm:small-diffusion} and~\ref{thm:large-diffusion}, we use the following lemma to extract a subsequence that converges strongly in $L^2(V)$.

\begin{lemma}
    \label{lem:l2-convergence}
    Let $\{v_m\} \subset \mathcal{D}_h$ satisfy
    \begin{equation*}
        \sup_m \int_V g_x(v_m(x)) \, \mathrm{d}\mu \leq C,
    \end{equation*}
    where $C > 0$ is a constant. Then there exist a subsequence $\{v_{m_k}\}$ and a function $v \in L^2(V)$ such that, as $k \to \infty$,
    \begin{equation*}
        v_{m_k} \to v \quad \text{in } V, \qquad v_{m_k} \to v \quad \text{in } L^2(V).
    \end{equation*}
\end{lemma}

\begin{proof}
By \eqref{eq:gx-lower-bound}, we have
\begin{equation}
    \label{eq:gx-pointwise-lower-bound}
    g_x(s) \geq -\mathrm{e}^{2h(x)}.
\end{equation}
For $t > 0$ and $s \ge 0$, applying \eqref{eq:gx-pointwise-lower-bound} at $\mathrm{e}^{-t/2}s$ gives
\begin{equation}
    \label{eq:gx-scaled-lower-bound}
    g_x(s) - ts^2 = \mathrm{e}^t g_x(\mathrm{e}^{-t/2}s) \ge -\mathrm{e}^{t+2h(x)}.
\end{equation}
Taking $t = 1$ and integrating with $s = v_m(x)$ gives
\begin{equation*}
    \|v_m\|_{L^2(V)}^2 \le C + \mathrm{e}\|\mathrm{e}^h\|_{L^2(V)}^2.
\end{equation*}
Since $L^2(V)$ is reflexive by Lemma~\ref{lem:h1-reflexive}, after passing to a subsequence we have $v_m \rightharpoonup v$ in $L^2(V)$ for some $v \in L^2(V)$. Testing against $\mathbf{1}_{\{x\}}$ for each $x \in V$ gives $v_m \to v$ in $V$ and $v \ge 0$.

To prove $v_m \to v$ in $L^2(V)$, fix $t > 0$. By \eqref{eq:gx-scaled-lower-bound}, Fatou's lemma gives
\begin{equation*}
    \begin{aligned}
        \int_V g_x(v(x)) \, \mathrm{d}\mu - t\|v\|_{L^2(V)}^2 & \le \liminf_{m \to \infty} \left(\int_V g_x(v_m(x)) \, \mathrm{d}\mu - t\|v_m\|_{L^2(V)}^2\right) \\
        & \le C - t\limsup_{m \to \infty} \|v_m\|_{L^2(V)}^2.
    \end{aligned}
\end{equation*}
By \eqref{eq:gx-pointwise-lower-bound}, we obtain
\begin{equation*}
    \limsup_{m \to \infty} \|v_m\|_{L^2(V)}^2 \le \|v\|_{L^2(V)}^2 + \frac{C + \|\mathrm{e}^h\|_{L^2(V)}^2}{t}.
\end{equation*}
Letting $t \to \infty$ and using the weak lower semicontinuity of the norm yields $\|v_m\|_{L^2(V)} \to \|v\|_{L^2(V)}$. Since $v_m \rightharpoonup v$ in $L^2(V)$,
\begin{equation*}
    \|v_m - v\|_{L^2(V)}^2 = \|v_m\|_{L^2(V)}^2 + \|v\|_{L^2(V)}^2 - 2\int_V v_m v \, \mathrm{d}\mu \to 0. \qedhere
\end{equation*}
\end{proof}

We first consider when positive solutions of \eqref{eq:stationary} converge to $\mathrm{e}^h$ in $L^2(V)$ as $d \to 0^+$.

\begin{proof}[Proof of Theorem~\ref{thm:small-diffusion}]
Let $\{d_n\}$ be any sequence of positive numbers tending to zero and set $v_n \coloneqq v_{d_n}$. At each $x \in V$, dividing \eqref{eq:stationary} by $v_n(x) > 0$ gives
\begin{equation*}
    \log v_n(x) = h(x) + \frac{d_n}{\mu(x)} \sum_{y \sim x} \omega_{xy} \left(\frac{v_n(y)}{v_n(x)} - 1\right) \ge h(x) - \frac{d_n}{\mu(x)} \sum_{y \sim x} \omega_{xy}.
\end{equation*}
For fixed $x$, the sum on the right is finite, so letting $n \to \infty$ gives
\begin{equation}
    \label{eq:small-diffusion-pointwise-liminf}
    \liminf_{n \to \infty} v_n(x) \ge \mathrm{e}^{h(x)}, \qquad x \in V.
\end{equation}

(i) Assume that
\begin{equation*}
    \limsup_{d \to 0^+} \int_V g_x(v_d(x)) \, \mathrm{d}\mu < \infty.
\end{equation*}
By Lemma~\ref{lem:l2-convergence}, we may pass to a subsequence, still denoted by $\{v_n\}$, such that for some $v \in L^2(V)$,
\begin{equation*}
    v_n \to v \quad \text{in } V, \qquad v_n \to v \quad \text{in } L^2(V).
\end{equation*}
Fix $x \in V$. From \eqref{eq:small-diffusion-pointwise-liminf} we have $v(x) \ge \mathrm{e}^{h(x)} > 0$. Since each vertex has only finitely many neighbors, we also have
\begin{equation*}
    \Delta v_n \to \Delta v \quad \text{in } V.
\end{equation*}
In particular, $d_n\Delta v_n(x) \to 0$, and \eqref{eq:stationary} reduces in the limit to
\begin{equation*}
    v(x)\log v(x) = h(x)v(x).
\end{equation*}
Dividing by $v(x)$ yields $v(x) = \mathrm{e}^{h(x)}$ at every vertex. Thus, along the chosen subsequence,
\begin{equation*}
    v_n \to \mathrm{e}^h \quad \text{in } L^2(V).
\end{equation*}

(ii) If $v_d \to \mathrm{e}^h$ in $L^2(V)$, then $\|v_d\|_{L^2(V)} \to \|\mathrm{e}^h\|_{L^2(V)}$, which proves necessity. Conversely, assume that
\begin{equation*}
    \limsup_{d \to 0^+} \|v_d\|_{L^2(V)} \le \|\mathrm{e}^h\|_{L^2(V)}.
\end{equation*}
Since $v_n\mathrm{e}^h \ge 0$, Fatou's lemma and \eqref{eq:small-diffusion-pointwise-liminf} give
\begin{equation*}
    \liminf_{n \to \infty} \int_V v_n \mathrm{e}^h \, \mathrm{d}\mu \ge \int_V \mathrm{e}^h \liminf_{n \to \infty} v_n \, \mathrm{d}\mu \ge \|\mathrm{e}^h\|_{L^2(V)}^2.
\end{equation*}
Expanding the square and using the assumed bound on $\|v_d\|_{L^2(V)}$, we obtain
\begin{equation*}
    \limsup_{n \to \infty} \int_V |v_n - \mathrm{e}^h|^2 \, \mathrm{d}\mu \le \limsup_{n \to \infty} \|v_n\|_{L^2(V)}^2 + \|\mathrm{e}^h\|_{L^2(V)}^2 - 2\liminf_{n \to \infty} \int_V v_n \mathrm{e}^h \, \mathrm{d}\mu \le 0.
\end{equation*}
Hence $v_n \to \mathrm{e}^h$ in $L^2(V)$. Since the original sequence $\{d_n\}$ is arbitrary, both (i) and (ii) follow as $d \to 0^+$.
\end{proof}

Then we study the limit of $w_d$ as $d \to \infty$, treating the cases $h \notin L^1(V)$ and $h \in L^1(V)$ separately.

\begin{proof}[Proof of Theorem~\ref{thm:large-diffusion}]
If $h \in L^1(V)$, then $1 + 2h(x) \le \mathrm{e}^{2h(x)}$ and $\mathrm{e}^h \in L^2(V)$ give
\begin{equation*}
    0 < \mu(V) \le \int_V \bigl(\mathrm{e}^{2h} - 2h\bigr) \, \mathrm{d}\mu < \infty.
\end{equation*}
Thus $\bar{h}$ is well-defined in (ii).

Let $d_n \to \infty$ and set $w_n \coloneqq w_{d_n}$. By \eqref{eq:large-diffusion-energy-upper-bound} in (i) or \eqref{eq:large-diffusion-mean-energy} in (ii), $J_{d_n,h}(w_n) \le C$ for some $C > 0$ and all sufficiently large $n$. By \eqref{eq:gx-pointwise-lower-bound} in the proof of Lemma~\ref{lem:l2-convergence} and the definition of $J_{d_n,h}$,
\begin{equation}
    \label{eq:large-diffusion-bounds}
    \int_V |\nabla w_n|^2 \, \mathrm{d}\mu \le \frac{4C + \|\mathrm{e}^h\|_{L^2(V)}^2}{2d_n} \to 0, \qquad \int_V g_x(w_n(x)) \, \mathrm{d}\mu \le 4C.
\end{equation}
By Lemma~\ref{lem:l2-convergence}, after passing to a subsequence we have $w_n \to w$ in $V$ and in $L^2(V)$ for some $w \ge 0$. For every edge $xy \in E$, \eqref{eq:large-diffusion-bounds} gives
\begin{equation*}
    \omega_{xy}|w_n(y) - w_n(x)|^2 \le \int_V |\nabla w_n|^2 \, \mathrm{d}\mu \to 0.
\end{equation*}
Thus $w(y) = w(x)$ whenever $y \sim x$. Since $G$ is connected, $w \equiv c$ for some $c \ge 0$. By \eqref{eq:large-diffusion-bounds}, $w_n \to c$ in $H^1(V)$ along this subsequence.

(i) Suppose, for contradiction, that $c > 0$. Since $w \equiv c$ belongs to $L^2(V)$, we have $\mu(V) < \infty$. By \eqref{eq:gx-pointwise-lower-bound}, Fatou's lemma and \eqref{eq:large-diffusion-bounds} give
\begin{equation*}
    \int_V g_x(c) \, \mathrm{d}\mu \le \liminf_{n \to \infty} \int_V g_x(w_n(x)) \, \mathrm{d}\mu \le 4C.
\end{equation*}
The same lower bound holds for $g_x(c)$, so $g_x(c)$ is integrable. By the definition of $g_x$,
\begin{equation*}
    h(x) = \log c - \frac{1}{2} - \frac{g_x(c)}{2c^2}.
\end{equation*}
The right-hand side is integrable because $\mu(V) < \infty$. This contradicts $h \notin L^1(V)$, so $c = 0$.

(ii) By \eqref{eq:log-lower-bound} with $a = c^2$ and $b = \mathrm{e}^{2\bar{h}}$,
\begin{equation}
    \label{eq:large-diffusion-constant-bound}
    \int_V g_x(c) \, \mathrm{d}\mu + \mu(V)\mathrm{e}^{2\bar{h}} = \mu(V)\left(c^2\log\frac{c^2}{\mathrm{e}^{2\bar{h}}} - c^2 + \mathrm{e}^{2\bar{h}}\right) \ge \mu(V)\bigl(c - \mathrm{e}^{\bar{h}}\bigr)^2.
\end{equation}
By \eqref{eq:gx-pointwise-lower-bound}, Fatou's lemma, \eqref{eq:large-diffusion-mean-energy} and \eqref{eq:large-diffusion-constant-bound}, we obtain
\begin{equation*}
    \begin{aligned}
        0 \le \limsup_{n \to \infty} 2d_n \int_V |\nabla w_n|^2 \, \mathrm{d}\mu & \le 4\limsup_{n \to \infty} J_{d_n,h}(w_n) - \liminf_{n \to \infty} \int_V g_x(w_n(x)) \, \mathrm{d}\mu \\
        & \le -\mu(V)\mathrm{e}^{2\bar{h}} - \int_V g_x(c) \, \mathrm{d}\mu \\
        & \le -\mu(V)\bigl(c - \mathrm{e}^{\bar{h}}\bigr)^2 \le 0.
    \end{aligned}
\end{equation*}
It follows that $c = \mathrm{e}^{\bar{h}}$ and $d_n \int_V |\nabla w_n|^2 \, \mathrm{d}\mu \to 0$.

In each case, every sequence $d_n \to \infty$ has a subsequence along which the asserted limits hold. This proves the theorem.
\end{proof}

%% file: sections/potential-well.tex
\section{The potential well}
\label{sec:potential-well}

For fixed $d > 0$, we compare the minimizers $u_\lambda$ for different values of $\lambda$ and identify their limit as $\lambda \to \infty$.

\begin{proof}[Proof of Theorem~\ref{thm:potential-well}(i)]
Fix $\lambda_0 \le \lambda_1 < \lambda_2$. For $i = 1, 2$, write $u_i \coloneqq u_{\lambda_i}$, $J_i \coloneqq J_{d,-\lambda_i a}$, and let $g_{i,x}$ denote $g_x$ with $h = -\lambda_i a$.

As in the proof of \cite[Proposition~2.19]{LegerSylvestre2025}, we compare the energies of the pointwise maximum and minimum
\begin{equation*}
    M \coloneqq \max\{u_1, u_2\}, \qquad m \coloneqq \min\{u_1, u_2\}.
\end{equation*}
Since $M + m = u_1 + u_2$ and $M - m = |u_1 - u_2|$, the reverse triangle inequality gives, on each edge $xy \in E$,
\begin{equation}
    \label{eq:well-edge-comparison}
    |M(y) - M(x)|^2 + |m(y) - m(x)|^2 \le |u_1(y) - u_1(x)|^2 + |u_2(y) - u_2(x)|^2.
\end{equation}
Thus $M, m \in H^1(V)$. We next show that for every $x \in V$,
\begin{equation}
    \label{eq:well-vertex-comparison}
    g_{1,x}(M(x)) + g_{2,x}(m(x)) \le g_{1,x}(u_1(x)) + g_{2,x}(u_2(x)).
\end{equation}
The difference
\begin{equation*}
    g_{2,x}(s) - g_{1,x}(s) = 2(\lambda_2 - \lambda_1)a(x)s^2
\end{equation*}
is nondecreasing for $s \ge 0$. If $u_2(x) > u_1(x)$, then
\begin{equation*}
    g_{2,x}(u_2(x)) - g_{1,x}(u_2(x)) \ge g_{2,x}(u_1(x)) - g_{1,x}(u_1(x)).
\end{equation*}
Rearranging gives
\begin{equation*}
    g_{1,x}(u_2(x)) + g_{2,x}(u_1(x)) \le g_{1,x}(u_1(x)) + g_{2,x}(u_2(x)).
\end{equation*}
This proves \eqref{eq:well-vertex-comparison} in this case.
If $u_2(x) \le u_1(x)$, then \eqref{eq:well-vertex-comparison} holds with equality.

The right-hand side of \eqref{eq:well-vertex-comparison} is integrable since $u_i \in \mathcal{D}_{-\lambda_i a}$. By \eqref{eq:gx-lower-bound}, both terms on the left are bounded below by $-\mathrm{e}^{-2\lambda_0 a(x)}$, which is integrable. Hence each term is integrable, so $M \in \mathcal{D}_{-\lambda_1 a}$ and $m \in \mathcal{D}_{-\lambda_2 a}$.

By the minimality of $u_1$ and $u_2$ and the inequalities \eqref{eq:well-edge-comparison} and \eqref{eq:well-vertex-comparison},
\begin{equation*}
    J_1(u_1) + J_2(u_2) \le J_1(M) + J_2(m) \le J_1(u_1) + J_2(u_2).
\end{equation*}
Since $J_1(M) \ge J_1(u_1)$ and $J_2(m) \ge J_2(u_2)$, we have $J_1(M) = J_1(u_1)$. The uniqueness in Theorem~\ref{thm:minimizer} gives $M = u_1$, hence $u_2 \le u_1$ on $V$.

Set $w \coloneqq u_1 - u_2$. Suppose, for contradiction, that $w$ vanishes at some vertex. At any vertex $x$ where $w(x) = 0$, subtracting \eqref{eq:potential-well} for $u_2$ from the same equation for $u_1$ gives
\begin{equation*}
    \frac{d}{\mu(x)} \sum_{y \sim x} \omega_{xy} w(y) + (\lambda_2 - \lambda_1)a(x)u_1(x) = 0.
\end{equation*}
All terms are nonnegative and $u_1(x) > 0$, so $a(x) = 0$ and $w(y) = 0$ for every $y \sim x$. Since $G$ is connected, it follows along paths that $w$ vanishes on $V$ and hence that $a$ vanishes on $V$. This contradicts $\Omega \ne V$. Thus $u_2(x) < u_1(x)$ for every $x \in V$.
\end{proof}

We now show that, as $\lambda \to \infty$, $u_\lambda$ converges in $H^1(V)$ to the solution of the Dirichlet problem~\eqref{eq:well-dirichlet}.

\begin{proof}[Proof of Theorem~\ref{thm:potential-well}(ii)]
By part (i), $u_\lambda(x)$ decreases as $\lambda$ increases and is positive for every $x \in V$. Hence the limit
\begin{equation*}
    U_d(x) \coloneqq \lim_{\lambda \to \infty} u_\lambda(x)
\end{equation*}
exists at every vertex. Since $0 \le U_d \le u_\lambda \le u_{\lambda_0}$ and $u_{\lambda_0} \in L^2(V)$, dominated convergence gives
\begin{equation}
    \label{eq:well-l2-limit}
    u_\lambda \to U_d \quad \text{in } L^2(V) \qquad \text{as } \lambda \to \infty.
\end{equation}

Fix $x \in V \setminus \Omega$. By \eqref{eq:potential-well},
\begin{equation*}
    \lambda a(x)u_\lambda(x) = d\Delta u_\lambda(x) - u_\lambda(x)\log u_\lambda(x).
\end{equation*}
Since $\Delta u_\lambda(x) \to \Delta U_d(x)$ and $u_\lambda(x)\log u_\lambda(x) \to U_d(x)\log U_d(x)$, the right-hand side has a finite limit. As $a(x) > 0$, it follows that $U_d(x) = 0$.

Now fix $x \in \Omega$. Since $a(x) = 0$, dividing \eqref{eq:potential-well} by $u_\lambda(x) > 0$ gives
\begin{equation*}
    \log u_\lambda(x) = \frac{d}{\mu(x)} \sum_{y \sim x} \omega_{xy} \left(\frac{u_\lambda(y)}{u_\lambda(x)} - 1\right) \ge -\frac{d}{\mu(x)} \sum_{y \sim x} \omega_{xy}.
\end{equation*}
Taking exponentials and letting $\lambda \to \infty$, we obtain
\begin{equation*}
    U_d(x) \ge \exp\left(-\frac{d}{\mu(x)} \sum_{y \sim x} \omega_{xy}\right) > 0.
\end{equation*}
Passing to the limit in \eqref{eq:potential-well} at $x$ gives $-d\Delta U_d(x) + U_d(x)\log U_d(x) = 0$. Thus $U_d$ solves \eqref{eq:well-dirichlet}.

To prove uniqueness, let $P$ and $Q$ be two solutions of \eqref{eq:well-dirichlet}. We compare $P$ with a multiple of $Q$, as in the proof of \cite[Proposition~2.1]{BulaiGladialiPellacci2026}. Since $\Omega$ is finite and $Q > 0$ on $\Omega$, there is a vertex $x_0 \in \Omega$ such that
\begin{equation*}
    r \coloneqq \max_{x \in \Omega} \frac{P(x)}{Q(x)} = \frac{P(x_0)}{Q(x_0)}.
\end{equation*}
Since $P = Q = 0$ outside $\Omega$, we have $P \le rQ$ on $V$. Since $P(x_0) = rQ(x_0)$, the definition of $\Delta$ gives $\Delta P(x_0) \le r\Delta Q(x_0)$. By \eqref{eq:well-dirichlet},
\begin{equation*}
    \log P(x_0) = \frac{d\Delta P(x_0)}{P(x_0)} \le \frac{d\Delta Q(x_0)}{Q(x_0)} = \log Q(x_0).
\end{equation*}
Thus $r \le 1$ and $P \le Q$ on $V$. Interchanging $P$ and $Q$ gives $P = Q$.

Note that $U_d \in \mathcal{D}_{-\lambda a}$ for every $\lambda \ge \lambda_0$. By the minimality of $u_\lambda$,
\begin{equation}
    \label{eq:well-minimality}
    J_{d,-\lambda a}(u_\lambda) \le J_{d,-\lambda a}(U_d).
\end{equation}
Take $h = -\lambda a$ in $g_x$. On $\Omega$, $a(x) = 0$, so $g_x$ is independent of $\lambda$. On $V \setminus \Omega$, $U_d = 0$ and \eqref{eq:gx-lower-bound} gives $g_x(u_\lambda(x)) \ge -\mathrm{e}^{-2\lambda a(x)}$. Then \eqref{eq:well-minimality} gives
\begin{equation*}
    2d\int_V \bigl(|\nabla u_\lambda|^2 - |\nabla U_d|^2\bigr) \, \mathrm{d}\mu \le \int_\Omega \bigl(g_x(U_d(x)) - g_x(u_\lambda(x))\bigr) \, \mathrm{d}\mu + \int_{V \setminus \Omega} \mathrm{e}^{-2\lambda a} \, \mathrm{d}\mu.
\end{equation*}
For each $x \in \Omega$, $g_x(u_\lambda(x)) \to g_x(U_d(x))$ by continuity. Since $\Omega$ is finite,
\begin{equation*}
    \lim_{\lambda \to \infty} \int_\Omega \bigl(g_x(U_d(x)) - g_x(u_\lambda(x))\bigr) \, \mathrm{d}\mu = 0.
\end{equation*}
For $x \in V \setminus \Omega$, $a(x) > 0$, so $\mathrm{e}^{-2\lambda a(x)} \to 0$. Since $0 \le \mathrm{e}^{-2\lambda a} \le \mathrm{e}^{-2\lambda_0 a} \in L^1(V)$, dominated convergence gives
\begin{equation*}
    \lim_{\lambda \to \infty} \int_{V \setminus \Omega} \mathrm{e}^{-2\lambda a} \, \mathrm{d}\mu = 0.
\end{equation*}
Thus
\begin{equation}
    \label{eq:well-gradient-limsup}
    \limsup_{\lambda \to \infty} \int_V |\nabla u_\lambda|^2 \, \mathrm{d}\mu \le \int_V |\nabla U_d|^2 \, \mathrm{d}\mu.
\end{equation}
Only finitely many edges have $U_d(y) - U_d(x) \ne 0$. Taking the limit on each of these edges gives
\begin{equation}
    \label{eq:well-gradient-pairing}
    \int_V \nabla u_\lambda \cdot \nabla U_d \, \mathrm{d}\mu \to \int_V |\nabla U_d|^2 \, \mathrm{d}\mu.
\end{equation}
Expanding the square and using \eqref{eq:well-gradient-limsup} and \eqref{eq:well-gradient-pairing}, we obtain
\begin{equation*}
    \limsup_{\lambda \to \infty} \int_V |\nabla(u_\lambda - U_d)|^2 \, \mathrm{d}\mu \le 0.
\end{equation*}
Together with \eqref{eq:well-l2-limit}, this proves $u_\lambda \to U_d$ in $H^1(V)$ as $\lambda \to \infty$.
\end{proof}

For each fixed $x \in V \setminus \Omega$, we now determine the rate at which $u_\lambda(x)$ tends to zero as $\lambda \to \infty$.

\begin{proof}[Proof of Theorem~\ref{thm:exterior-decay}]
We prove by induction on the integer $m \ge 0$ that, for every $x \in V$ with $k(x) \ge m$,
\begin{equation}
    \label{eq:exterior-induction}
    \lim_{\lambda \to \infty} \lambda^m u_\lambda(x) =
    \begin{cases}
        C_d(x), & k(x) = m,\\
        0, & k(x) > m.
    \end{cases}
\end{equation}
By Theorem~\ref{thm:potential-well}(ii), $u_\lambda \to U_d$ in $L^2(V)$ and hence at every vertex, since $\mu(x) > 0$ for each $x \in V$.

As $C_d = U_d$ on $\Omega$ and $U_d = 0$ on $V \setminus \Omega$, this proves \eqref{eq:exterior-induction} for $m = 0$.

Suppose that \eqref{eq:exterior-induction} holds for some $m \ge 0$. Fix $x \in V$ with $k(x) \ge m + 1$ and set $v_\lambda \coloneqq \lambda^m u_\lambda$. Multiplying \eqref{eq:potential-well} by $\lambda^m$, we obtain
\begin{equation}
    \label{eq:exterior-scaled}
    \left(a(x) - \frac{m\log\lambda}{\lambda}\right) \lambda^{m + 1} u_\lambda(x) = d\Delta v_\lambda(x) - v_\lambda(x)\log v_\lambda(x).
\end{equation}
Since $k(x) > m$, \eqref{eq:exterior-induction} gives $v_\lambda(x) \to 0$, so $v_\lambda(x)\log v_\lambda(x) \to 0$. Since every neighbor $y$ of $x$ satisfies $k(y) \ge k(x) - 1 \ge m$, \eqref{eq:exterior-induction} gives
\begin{equation*}
    \lim_{\lambda \to \infty} d\Delta v_\lambda(x) = \frac{d}{\mu(x)} \sum_{\substack{y \sim x \\ k(y) = m}} \omega_{xy} C_d(y).
\end{equation*}
As $a(x) > 0$ and $m\log\lambda/\lambda \to 0$, it follows from \eqref{eq:exterior-scaled} that
\begin{equation*}
    \lim_{\lambda \to \infty} \lambda^{m + 1} u_\lambda(x) = \frac{d}{\mu(x)a(x)} \sum_{\substack{y \sim x \\ k(y) = m}} \omega_{xy} C_d(y).
\end{equation*}
If $k(x) = m + 1$, then $k(x) - 1 = m$. Thus the sum over the neighbors $y$ with $k(y) = m$ is precisely the sum in \eqref{eq:exterior-coefficient}, and
\begin{equation*}
    \lim_{\lambda \to \infty} \lambda^{m + 1} u_\lambda(x) = C_d(x).
\end{equation*}

If $k(x) > m + 1$, then every neighbor $y$ of $x$ satisfies $k(y) \ge k(x) - 1 > m$. Hence the sum over the neighbors with $k(y) = m$ is empty, and
\begin{equation*}
    \lim_{\lambda \to \infty} \lambda^{m + 1} u_\lambda(x) = 0.
\end{equation*}
Together, these two cases prove \eqref{eq:exterior-induction} for $m + 1$.

Finally, we prove by induction on $k(x)$ that $0 < C_d(x) < \infty$ for every $x \in V$. If $k(x) = 0$, this follows from $C_d(x) = U_d(x) > 0$.

Now suppose $k(x) \ge 1$. A shortest path from $x$ to $\Omega$ starts with an edge to a neighbor $y$ satisfying $k(y) = k(x) - 1$. Thus the sum in \eqref{eq:exterior-coefficient} has at least one term. By local finiteness, it has only finitely many terms. Each is positive and finite by the induction hypothesis and the positivity of the edge weights. Hence $0 < C_d(x) < \infty$.

Taking $m = k(x)$ in \eqref{eq:exterior-induction}, we conclude that for every $x \in V \setminus \Omega$,
\begin{equation*}
    \lim_{\lambda \to \infty} \lambda^{k(x)} u_\lambda(x) = C_d(x) \in (0, \infty). \qedhere
\end{equation*}
\end{proof}